\documentclass[11pt,a4paper]{article}
\usepackage[margin=28mm]{geometry}
\usepackage[T1]{fontenc}
\usepackage{lmodern}
\usepackage{amsmath,amssymb,amsthm}
\usepackage{microtype}
\usepackage[hidelinks]{hyperref}
\newtheorem{theorem}{Theorem}[section]
\newtheorem{proposition}[theorem]{Proposition}
\newtheorem{lemma}[theorem]{Lemma}
\theoremstyle{definition}
\newtheorem{definition}[theorem]{Definition}
\newtheorem{remark}[theorem]{Remark}
\newcommand{\R}{\mathbb R}
\title{Improved bounds for Khachiyan's initialisation\\for the minimum volume covering ellipsoid problem}
\author{Elizabeth Harris}
\date{}
\begin{document}
\maketitle
\begin{abstract}
We study the problem of computing the minimum volume covering ellipsoid of a set of $n$ points in $\R^d$. Khachiyan's algorithm solves the dual problem using an equal-weight initialisation. We show that the objective value of this initialisation is within $d\log(n/d)$ of the optimum, improving the previous bound of $d\log n$. Our proof relates the quantities in Khachiyan's analysis to leverage scores and bounds each term separately. An alternative proof uses the upper bound on optimal weights for D-optimal design. As a consequence, the $4d\log d$ bound for Kumar--Y\i ld\i r\i m initialisation, previously available for symmetric point sets, also holds without the symmetry assumption. We briefly discuss the role of these bounds in convergence analysis.
\end{abstract}

\section{Introduction}
The minimum volume covering ellipsoid (MVCE) problem arises in many applied and theoretical areas. Statistical applications include outlier detection~\cite{Titterington1978}, clustering~\cite{Rosen1965}, and the closely related D-optimal design problem~\cite{Silvey1980}. In fact, the MVCE and D-optimal design problems are dual to one another~\cite{Sibson1972,Titterington1975}. Containing ellipsoids are also used in parameter identification and control theory to describe uncertainty sets for parameters and state vectors~\cite{Schweppe1968,Chernousko2005}, and in computational geometry and computer graphics~\cite{Eberly2006}.

Many algorithms have been studied for computing MVCEs and D-optimal designs, including Frank--Wolfe type algorithms~\cite{FrankWolfe1956,Wolfe1970,Atwood1973,Khachiyan1996,KumarYildirim2005}. Their initial solutions provide a natural starting point for studying the quality of the approximation. Khachiyan places equal weight on all points and bounds the resulting objective gap by $d\log n$~\cite{Khachiyan1996}.

In this paper, we re-examine that initialisation bound. We show that the equal-weight solution is within $d\log(n/d)$ of the optimal objective value. The main proof revisits Khachiyan's analysis, but rather than bounding each term using their sum, we identify each term as a leverage score and use its individual upper bound. An alternative proof uses the upper bound on optimal weights for D-optimal design due to Atwood~\cite{Atwood1973}. The same result extends the $4d\log d$ bound for Kumar--Y\i ld\i r\i m initialisation to nonsymmetric point sets, matching the bound previously available in the symmetric case.

Section~\ref{sec:problem} introduces the problem formulation, notation and primal feasibility condition. Section~\ref{sec:bound} gives the improved initialisation bound. Section~\ref{sec:KY} discusses the consequence for Kumar--Y\i ld\i r\i m initialisation. Section~\ref{sec:discussion} considers the implications for subsequent convergence analysis. Appendix~\ref{app:alternative} presents the alternative proof.

\paragraph{Use of AI tools.}
ChatGPT was used to assist with the organisation, wording and LaTeX preparation of this manuscript, and to flag points requiring clarification during review. The mathematical results and proofs were developed by the author, who reviewed the manuscript and takes responsibility for its content.

\section{Problem formulation and notation}\label{sec:problem}
Let $\mathcal{X}=\{\boldsymbol{x}_1,\ldots,\boldsymbol{x}_n\}\subset\R^d$, where the points span $\R^d$. We consider ellipsoids centred at the origin. The non-centred problem can be treated through a centred formulation in one higher dimension~\cite{Titterington1975}. We use $d$ for the working dimension throughout. Define the ellipsoid
\[
E(\boldsymbol{Q})=\{\boldsymbol{x}\in\R^d:\boldsymbol{x}^\top \boldsymbol{Q}\boldsymbol{x}\le d\},
\]
where $\boldsymbol{Q}$ is a symmetric positive definite matrix. Its volume is
\[
\operatorname{vol}(E(\boldsymbol{Q}))=d^{d/2}\Omega_d\det(\boldsymbol{Q})^{-1/2},
\]
where $\Omega_d$ denotes the volume of the unit ball in $\R^d$~\cite{Todd2016}. The centred MVCE problem can therefore be written as
\begin{equation}\tag{P}\label{eq:primal}
\begin{aligned}
\underset{\boldsymbol{Q}\succ0}{\text{minimise}}\quad & f(\boldsymbol{Q})=-\log\det \boldsymbol{Q}\\
\text{subject to}\quad & \boldsymbol{x}_i^\top \boldsymbol{Q}\boldsymbol{x}_i\le d,\qquad i=1,\ldots,n.
\end{aligned}
\end{equation}
Its dual is the D-optimal design problem,
\begin{equation}\tag{D}\label{eq:dual}
\begin{aligned}
\underset{\boldsymbol{u}\in\R^n}{\text{maximise}}\quad & g(\boldsymbol{u})=\log\det\left(\sum_{i=1}^n u_i \boldsymbol{x}_i \boldsymbol{x}_i^\top\right)\\
\text{subject to}\quad & \sum_{i=1}^n u_i=1,\qquad \boldsymbol{u}\ge0.
\end{aligned}
\end{equation}
The vector $\boldsymbol{u}$ is called the design vector. Let $\boldsymbol{X}\in\R^{n\times d}$ have rows $\boldsymbol{x}_i^\top$, and let $\boldsymbol{U}=\operatorname{diag}(\boldsymbol{u})$. Then we can write
\[
\sum_{i=1}^n u_i \boldsymbol{x}_i \boldsymbol{x}_i^\top=\boldsymbol{X}^\top \boldsymbol{U}\boldsymbol{X},
\qquad g(\boldsymbol{u})=\log\det(\boldsymbol{X}^\top \boldsymbol{U}\boldsymbol{X}).
\]
Whenever this matrix is positive definite, define
\begin{equation}\label{eq:Qomega}
\boldsymbol{Q}(\boldsymbol{u})=(\boldsymbol{X}^\top \boldsymbol{U}\boldsymbol{X})^{-1},\qquad
\omega_i(\boldsymbol{u})=\boldsymbol{x}_i^\top \boldsymbol{Q}(\boldsymbol{u})\boldsymbol{x}_i.
\end{equation}
All uses of $\boldsymbol{Q}(\boldsymbol{u})$ and $\omega_i(\boldsymbol{u})$ below assume this inverse exists. We write $g^*$ for the optimal value of \eqref{eq:dual}, and $g^*-g(\boldsymbol{u})$ for the objective gap.

\subsection{Optimality and primal feasibility}
We recall the following duality and optimality results, which will be used in the analysis.
\begin{theorem}[Duality~\cite{Sibson1972}]
Assume that $\boldsymbol{x}_1,\ldots,\boldsymbol{x}_n$ span $\R^d$. Then \eqref{eq:primal} has a unique optimal solution, \eqref{eq:dual} has an optimal solution with $\boldsymbol{X}^\top \boldsymbol{U}\boldsymbol{X}$ unique, and
\[
f^*=f(\boldsymbol{Q}^*)=g(\boldsymbol{u}^*)=g^*.
\]
\end{theorem}
\begin{proposition}[{Optimality conditions~\cite[Proposition 2.6]{Todd2016}}]\label{prop:optimality}
A feasible design $\boldsymbol{u}$ with $\boldsymbol{X}^\top \boldsymbol{U}\boldsymbol{X}\succ0$ is optimal, and $\boldsymbol{Q}(\boldsymbol{u})$ is optimal for \eqref{eq:primal}, if and only if
\[
\omega_i(\boldsymbol{u})\le d\quad\text{for all }i,
\qquad \omega_i(\boldsymbol{u})=d\quad\text{if }u_i>0.
\]
\end{proposition}
\begin{samepage}
\noindent Additionally, the main proof uses the following relaxation of primal feasibility.
\begin{definition}[\cite{KhachiyanTodd1993,ToddYildirim2007}]
Let $\varepsilon\ge0$. A feasible design $\boldsymbol{u}$ with $\boldsymbol{X}^\top \boldsymbol{U}\boldsymbol{X}\succ0$ is $\varepsilon$-primal feasible if
\[
\omega_i(\boldsymbol{u})\le(1+\varepsilon)d,\qquad i=1,\ldots,n.
\]
\end{definition}
\end{samepage}
\noindent Define the primal feasibility violation by
\begin{equation}\label{eq:delta}
\delta(\boldsymbol{u})=\max_{1\le i\le n}\left\{\frac{\omega_i(\boldsymbol{u})-d}{d}\right\}.
\end{equation}
Thus $\delta(\boldsymbol{u})\le\varepsilon$ is precisely the $\varepsilon$-primal feasibility condition. The following result connects this condition to the objective gap.
\begin{proposition}[{\cite[Lemma 2]{Khachiyan1996}; \cite[Theorem 4.1]{ToddYildirim2007}}]\label{prop:gap}
If $\boldsymbol{u}$ is $\varepsilon$-primal feasible, then $\boldsymbol{u}$ and $(1+\varepsilon)^{-1}\boldsymbol{Q}(\boldsymbol{u})$ are within $d\log(1+\varepsilon)$ of the optimal objective values in \eqref{eq:dual} and \eqref{eq:primal}, respectively. In particular,
\[
g^*-g(\boldsymbol{u})\le d\log(1+\varepsilon).
\]
\end{proposition}

\section{Improved bound for Khachiyan's initialisation}\label{sec:bound}
Khachiyan's initialisation places equal weight on every point:
\[
\boldsymbol{u}_K=\left(\frac1n,\ldots,\frac1n\right),\qquad \boldsymbol{U}_K=\operatorname{diag}(\boldsymbol{u}_K).
\]
We begin by introducing the leverage scores used in the proof, then compare their individual bounds with the sum used in the original analysis.

\subsection{Leverage scores and the quantities \texorpdfstring{$u_i\omega_i(\boldsymbol{u})$}{u-i omega-i(u)}}
For a full column rank matrix $\boldsymbol{X}\in\R^{n\times d}$, the $i$th leverage score is the $i$th diagonal entry of the hat matrix:
\[
\boldsymbol{H}=\boldsymbol{X}(\boldsymbol{X}^\top \boldsymbol{X})^{-1}\boldsymbol{X}^\top,\qquad
\ell_i(\boldsymbol{X})=\boldsymbol{e}_i^\top \boldsymbol{H}\boldsymbol{e}_i=\boldsymbol{x}_i^\top(\boldsymbol{X}^\top \boldsymbol{X})^{-1}\boldsymbol{x}_i,
\]
where $\boldsymbol{e}_i$ is the $i$th coordinate vector in $\R^n$.
Since the hat matrix is symmetric and idempotent, its diagonal entries satisfy
\begin{equation}\label{eq:leverage-properties}
0\le\ell_i(\boldsymbol{X})\le1,\qquad
\sum_{i=1}^n\ell_i(\boldsymbol{X})=\operatorname{rank}(\boldsymbol{X})=d.
\end{equation}
The next identity links these scores to the quantities appearing in the MVCE analysis.
\begin{lemma}\label{lem:identity}
Let $\boldsymbol{u}$ be feasible for \eqref{eq:dual}, with $\boldsymbol{X}^\top \boldsymbol{U}\boldsymbol{X}\succ0$. Then
\[
u_i\omega_i(\boldsymbol{u})=\ell_i(\sqrt{\boldsymbol{U}} \boldsymbol{X}),\qquad i=1,\ldots,n.
\]
\end{lemma}
\begin{proof}
Consider $\boldsymbol{Y}=\sqrt{\boldsymbol{U}} \boldsymbol{X}$. We have chosen this matrix so that $\boldsymbol{Y}^\top \boldsymbol{Y}=\boldsymbol{X}^\top \boldsymbol{U}\boldsymbol{X}$. Its $i$th row is $\boldsymbol{y}_i^\top=\sqrt{u_i}\boldsymbol{x}_i^\top$, and hence
\begin{align*}
\ell_i(\boldsymbol{Y})
&=\boldsymbol{y}_i^\top(\boldsymbol{Y}^\top \boldsymbol{Y})^{-1}\boldsymbol{y}_i\\
&=(\sqrt{u_i}\boldsymbol{x}_i)^\top(\boldsymbol{X}^\top \boldsymbol{U}\boldsymbol{X})^{-1}(\sqrt{u_i}\boldsymbol{x}_i)\\
&=u_i \boldsymbol{x}_i^\top(\boldsymbol{X}^\top \boldsymbol{U}\boldsymbol{X})^{-1}\boldsymbol{x}_i\\
&=u_i\omega_i(\boldsymbol{u}).\qedhere
\end{align*}
\end{proof}

\subsection{From the previous analysis to the improved bound}
Writing $\boldsymbol{\omega}(\boldsymbol{u})=(\omega_1(\boldsymbol{u}),\ldots,\omega_n(\boldsymbol{u}))^\top$, Khachiyan's original analysis relies on the following observation:
\begin{equation}\label{eq:sum}
\begin{aligned}
\boldsymbol{u}^\top\boldsymbol{\omega}(\boldsymbol{u})
&=\sum_{i=1}^n u_i \boldsymbol{x}_i^\top(\boldsymbol{X}^\top \boldsymbol{U}\boldsymbol{X})^{-1}\boldsymbol{x}_i\\
&=\operatorname{tr}\left((\boldsymbol{X}^\top \boldsymbol{U}\boldsymbol{X})^{-1}(\boldsymbol{X}^\top \boldsymbol{U}\boldsymbol{X})\right)\\
&=d.
\end{aligned}
\end{equation}
For the equal-weight initialisation, this gives $\omega_i(\boldsymbol{u}_K)\le nd$ for every $i$. Applying Proposition~\ref{prop:gap} then yields
\[
g^*-g(\boldsymbol{u}_K)\le d\log\left(\frac{nd-d}{d}+1\right)=d\log n.
\]

Instead of using the sum to bound each term, we can bound each term individually. Lemma~\ref{lem:identity} tells us that $u_i\omega_i(\boldsymbol{u})$ is a leverage score and is therefore at most one. We use this individual bound to replace $nd$ by $n$, then apply Proposition~\ref{prop:gap} to obtain the improved objective gap.

\begin{theorem}\label{thm:main}
Let $\boldsymbol{u}_K=(1/n,\ldots,1/n)$. Then $\boldsymbol{u}_K$ is $(n/d-1)$-primal feasible, and
\begin{equation}\label{eq:main-gap}
g^*-g(\boldsymbol{u}_K)\le d\log\left(\frac nd\right).
\end{equation}
\end{theorem}
\begin{proof}
Using Lemma~\ref{lem:identity} and \eqref{eq:leverage-properties}, for each $i$ we have
\[
1\ge\ell_i(\sqrt{\boldsymbol{U}_K}\boldsymbol{X})=(\boldsymbol{u}_K)_i\omega_i(\boldsymbol{u}_K)
=\frac1n\omega_i(\boldsymbol{u}_K).
\]
Thus $\omega_i(\boldsymbol{u}_K)\le n$ for every $i$. Substituting this bound into \eqref{eq:delta} gives
\[
\delta(\boldsymbol{u}_K)=\max_i\left\{\frac{\omega_i(\boldsymbol{u}_K)-d}{d}\right\}
\le\frac{n-d}{d}=\frac nd-1.
\]
Applying Proposition~\ref{prop:gap} now yields
\[
g^*-g(\boldsymbol{u}_K)\le d\log\left(1+\frac nd-1\right)
=d\log\left(\frac nd\right).\qedhere
\]
\end{proof}
\begin{remark}\label{rem:equal-weight-optimal}
When $n=d$, applying Theorem~\ref{thm:main} gives an objective gap of $d\log(d/d)=0$. Thus the improved bound directly recovers the optimality of the equal-weight initialisation.
\end{remark}
\noindent Appendix~\ref{app:alternative} gives a second proof of \eqref{eq:main-gap}, using the upper bound on optimal weights for D-optimal design.

\section{Kumar--Y\i ld\i r\i m initialisation}\label{sec:KY}
Kumar and Y\i ld\i r\i m use the Betke--Henk algorithm to select a subset of at most $2d$ points spanning $\R^d$~\cite{BetkeHenk1993}. Their initialisation places equal weight on the selected points and zero weight on the remaining points. The subset construction, its volume guarantee and the initial weights are given in Algorithms~3.1 and 4.2 and Lemma~3.1 of their paper~\cite{KumarYildirim2005}.

We can view these weights as Khachiyan's initialisation for the restricted problem. Theorem~\ref{thm:main} therefore bounds the objective gap for that problem. To bound the initial objective gap for the full problem, we also need to account for the difference between the optimal values of the two problems.

We follow the approach in Kumar and Y\i ld\i r\i m's proof of Theorem~4.2, equations (48)--(49)~\cite{KumarYildirim2005}, and use the explicit-constant presentation by Todd~\cite[proof of Corollary 3.4]{Todd2016}. Replacing the restricted-initialisation estimate by Theorem~\ref{thm:main} gives the following bound without requiring each input point to represent the pair $\pm\boldsymbol{x}_i$.

\begin{theorem}\label{thm:KY}
Let $d\ge2$, and let $\boldsymbol{u}_{\mathrm{KY}}$ be the Kumar--Y\i ld\i r\i m initialisation. Then
\begin{equation}\label{eq:KY-gap}
g^*-g(\boldsymbol{u}_{\mathrm{KY}})\le4d\log d.
\end{equation}
\end{theorem}
\begin{proof}
Let $\mathcal S$ denote the selected subset and let $\bar g$ be the optimal objective value for the restricted problem. We bound the full initial objective gap by writing
\begin{equation}\label{eq:KY-decomposition}
g^*-g(\boldsymbol{u}_{\mathrm{KY}})
=(g^*-\bar g)+(\bar g-g(\boldsymbol{u}_{\mathrm{KY}})).
\end{equation}
The second term is the objective gap for equal weights on $\mathcal S$. Since $|\mathcal S|\le2d$, Theorem~\ref{thm:main} gives
\begin{equation}\label{eq:KY-restricted}
\bar g-g(\boldsymbol{u}_{\mathrm{KY}})
\le d\log\left(\frac{|\mathcal S|}{d}\right)
\le d\log\left(\frac{2d}{d}\right)=d\log2.
\end{equation}

\noindent The first term compares the optimal values of the full and restricted problems. The volume comparison from Kumar and Y\i ld\i r\i m's analysis, in the explicit form given by Todd~\cite[proof of Corollary 3.4]{Todd2016}, gives
\begin{equation}\label{eq:KY-full-restricted}
g^*-\bar g\le2\log(d^d d!).
\end{equation}
Combining \eqref{eq:KY-decomposition}--\eqref{eq:KY-full-restricted}, we obtain
\[
\begin{aligned}
g^*-g(\boldsymbol{u}_{\mathrm{KY}})
&=(g^*-\bar g)+(\bar g-g(\boldsymbol{u}_{\mathrm{KY}}))\\
&\le2\log(d^d d!)+d\log2\\
&\le4d\log d.
\end{aligned}
\]
The last inequality uses the sharper estimate from Stirling's formula in Todd's proof~\cite[proof of Corollary 3.4]{Todd2016}, which absorbs the $d\log2$ term.
\end{proof}

\noindent In the symmetric case, the initialisation places equal weight on $d$ representatives and is therefore optimal for the restricted problem, as noted in Remark~\ref{rem:equal-weight-optimal}. This recovers the symmetric-case bound without invoking the separate example used in Todd's proof~\cite[Example 2.4 and proof of Corollary 3.4]{Todd2016}.

\section{Discussion}\label{sec:discussion}
The main result sharpens the guarantee for Khachiyan's equal-weight initialisation from $d\log n$ to $d\log(n/d)$. The leverage score interpretation explains the improvement within the structure of the original analysis. The alternative proof in Appendix~\ref{app:alternative} gives a different perspective through the bound on optimal design weights. The same initialisation result also provides the improved estimate used in Section~\ref{sec:KY} for the restricted problem in the KY analysis.

Finally, initial objective gaps are an ingredient in convergence analyses for Frank--Wolfe type algorithms~\cite{Khachiyan1996,ToddYildirim2007,Todd2016}. The improved upper bounds on the initial objective gaps can therefore replace the existing bounds in those analyses. Studying these initialisation bounds also prompted a closer examination of how objective progress is converted into an iteration count. A more detailed investigation of iteration complexity is the subject of ongoing joint work~\cite{HarrisShawCarmody2026}.

\clearpage
\appendix
\section{An alternative proof using optimal weights}\label{app:alternative}
This proof begins with an upper bound on the weights in an optimal D-optimal design. We prove that bound using leverage scores, then use the resulting matrix inequality to compare the two objective values.
\begin{lemma}[{\cite[Corollary 1.2]{Atwood1973}}]\label{lem:weights}
Let $\boldsymbol{u}^*$ be an optimal solution to \eqref{eq:dual}. Then $u_i^*\le1/d$ for every $i$.
\end{lemma}
\begin{proof}
Using Lemma~\ref{lem:identity}, \eqref{eq:leverage-properties}, and Proposition~\ref{prop:optimality}, we have
\begin{align*}
1&\ge\ell_i(\sqrt{\boldsymbol{U}^*}\boldsymbol{X})\\
&=u_i^*\omega_i(\boldsymbol{u}^*)\\
&=\begin{cases}u_i^*d,&u_i^*>0,\\0,&u_i^*=0,\end{cases}\\
&=u_i^*d.
\end{align*}
Since $d>0$, it follows that $u_i^*\le1/d$.
\end{proof}
\begin{lemma}\label{lem:matrix}
Let $\boldsymbol{u}^*$ be an optimal solution to \eqref{eq:dual}. Then
\[
\boldsymbol{X}^\top \boldsymbol{U}^*\boldsymbol{X}\preceq\frac1d\boldsymbol{X}^\top \boldsymbol{X}.
\]
\end{lemma}
\begin{proof}
The matrix $\boldsymbol{U}^*$ is diagonal, and Lemma~\ref{lem:weights} gives $0\le u_i^*\le1/d$. Thus
\[
0\preceq \boldsymbol{U}^*\preceq\frac1d \boldsymbol{I},
\]
where $\boldsymbol{I}$ is the identity matrix.
Multiplying on the left by $\boldsymbol{X}^{\top}$ and on the right by $\boldsymbol{X}$ preserves the semidefinite ordering, giving
\[
0\preceq \boldsymbol{X}^\top \boldsymbol{U}^*\boldsymbol{X}\preceq\frac1d\boldsymbol{X}^\top \boldsymbol{X}.\qedhere
\]
\end{proof}
\begin{proof}[Alternative proof of \eqref{eq:main-gap}]
Write $\boldsymbol{U}_K=\frac1n\boldsymbol{I}$. Then by Lemma~\ref{lem:matrix},
\begin{align*}
g^*-g(\boldsymbol{u}_K)
&=\log\det(\boldsymbol{X}^\top \boldsymbol{U}^*\boldsymbol{X})-\log\det(\boldsymbol{X}^\top \boldsymbol{U}_K\boldsymbol{X})\\
&\le\log\det\left(\frac1d\boldsymbol{X}^\top \boldsymbol{X}\right)
-\log\det\left(\frac1n\boldsymbol{X}^\top \boldsymbol{X}\right)\\
&=-d\log d+\log\det(\boldsymbol{X}^\top \boldsymbol{X})
+d\log n-\log\det(\boldsymbol{X}^\top \boldsymbol{X})\\
&=d\log\left(\frac nd\right).\qedhere
\end{align*}
\end{proof}


\clearpage
\begin{thebibliography}{99}
\bibitem{Atwood1973} C.~L. Atwood. Sequences converging to D-optimal designs of experiments. \emph{The Annals of Statistics}, 1(2):342--352, 1973.
\bibitem{BetkeHenk1993} U. Betke and M. Henk. Approximating the volume of convex bodies. \emph{Discrete Computational Geometry}, 10:15--21, 1993.
\bibitem{Chernousko2005} F.~L. Chernousko. Ellipsoidal state estimation for dynamical systems. \emph{Nonlinear Analysis: Theory, Methods \& Applications}, 63(5--7):872--879, 2005.
\bibitem{Eberly2006} D. Eberly. \emph{3D Game Engine Design: A Practical Approach to Real-Time Computer Graphics}. CRC Press, San Francisco, 2006.
\bibitem{FrankWolfe1956} M. Frank and P. Wolfe. An algorithm for quadratic programming. \emph{Naval Research Logistics Quarterly}, 3(1--2):95--110, 1956.
\bibitem{HarrisShawCarmody2026} E. Harris and J. Shaw-Carmody. New analysis on the iteration complexity of Frank--Wolfe for the minimum volume covering ellipsoid problem. In preparation, 2026.
\bibitem{Khachiyan1996} L.~G. Khachiyan. Rounding of polytopes in the real number model of computation. \emph{Mathematics of Operations Research}, 21(2):307--320, 1996.
\bibitem{KhachiyanTodd1993} L.~G. Khachiyan and M.~J. Todd. On the complexity of approximating the maximal inscribed ellipsoid for a polytope. \emph{Mathematical Programming}, 61(1--3):137--159, 1993.
\bibitem{KumarYildirim2005} P. Kumar and E.~A. Y\i ld\i r\i m. Minimum-volume enclosing ellipsoids and core sets. \emph{Journal of Optimization Theory and Applications}, 126(1):1--21, 2005.
\bibitem{Rosen1965} J.~B. Rosen. Pattern separation by convex programming. \emph{Journal of Mathematical Analysis and Applications}, 10(1):123--134, 1965.
\bibitem{Schweppe1968} F. Schweppe. Recursive state estimation: Unknown but bounded errors and system inputs. \emph{IEEE Transactions on Automatic Control}, 13(1):22--28, 1968.
\bibitem{Sibson1972} R. Sibson. Discussion of Dr Wynn's and of Dr Laycock's papers. \emph{Journal of the Royal Statistical Society: Series B (Methodological)}, 34(2):181--183, 1972.
\bibitem{Silvey1980} S.~D. Silvey. \emph{Optimal Design: An Introduction to the Theory for Parameter Estimation}. Chapman and Hall/CRC, London, 1980.
\bibitem{Titterington1975} D.~M. Titterington. Optimal design: some geometrical aspects of D-optimality. \emph{\mbox{Biometrika}}, 62(2):313--320, 1975.
\bibitem{Titterington1978} D.~M. Titterington. Estimation of correlation coefficients by ellipsoidal trimming. \emph{Journal of the Royal Statistical Society: Series C (Applied Statistics)}, 27(3):227--234, 1978.
\bibitem{Todd2016} M.~J. Todd. \emph{Minimum-Volume Ellipsoids: Theory and Algorithms}. SIAM, Philadelphia, 2016.
\bibitem{ToddYildirim2007} M.~J. Todd and E.~A. Y\i ld\i r\i m. On Khachiyan's algorithm for the computation of minimum-volume enclosing ellipsoids. \emph{Discrete Applied Mathematics}, 155(13):1731--1744, 2007.
\bibitem{Wolfe1970} P. Wolfe. Convergence theory in nonlinear programming. In \emph{Integer and Nonlinear Programming}, pages 1--36, 1970.
\end{thebibliography}
\end{document}